\documentclass[reqno,a4paper]{amsart}
\usepackage[utf8]{inputenc}
\usepackage[T1]{fontenc}
\usepackage{amssymb,amsthm,amsmath,mathtools}
\usepackage[hypertexnames=false,hidelinks]{hyperref}
\usepackage{booktabs}
\usepackage{fancyvrb}

\theoremstyle{plain}
\newtheorem{theorem}{Theorem}[section]
\newtheorem{proposition}[theorem]{Proposition}

\theoremstyle{remark}

\newtheorem{remark}[theorem]{Remark}

\numberwithin{equation}{section}
\allowdisplaybreaks[1]

\DeclareMathOperator{\Tr}{Tr}
\DeclareMathOperator{\GL}{GL}

\begin{document}

\title[Invariant anti-commuting variety of $6\times 6$ matrices]{The coordinate ring of the invariant anti-commuting variety of $6\times 6$ matrices}

\author{R.~Turdibaev}
\author{L.~Umarova}

\address[Rustam Turdibaev, Laylo Umarova]{Department of Mathematics, New Uzbekistan University, Movarounnahr 1, 100007 Tashkent, Uzbekistan}

\email[R.~Turdibaev]{r.turdibaev@newuu.uz}
\email[L.~Umarova]{l.navruzova@newuu.uz}

\begin{abstract}
We establish the description of the ring of polynomial invariants of two anti-commuting matrices of size $6$ over the field of complex numbers.  It is minimally generated by 15 trace functions subject to 28 relations. As an application, it is shown that fourteen of the fifteen generators constitute a minimal separating set, while for pairs of matrices of size at most five no generator can be omitted. This ring is Cohen--Macaulay and an optimal homogeneous system of parameters is found.
\end{abstract}


\maketitle


\section{Introduction}

The classification of pairs or tuples of matrices up to simultaneous conjugation is a well-known wild problem. Therefore, as a first approximation, the study of the geometric invariant theory (GIT) quotient
$\mathcal{M}_n(\mathbb{C})^2/\!/\GL_n(\mathbb{C})$ is suggested. The points of this categorical quotient are in one-to-one correspondence with the isomorphism classes of the semisimple $n$-dimensional representations of a free associative algebra in two variables by Artin~\cite{Artin}. The coordinate ring of $\mathcal{M}_n(\mathbb{C})^2/\!/\GL_n(\mathbb{C})$, denoted by $C_{n2}$ in the literature, is the ring of polynomial invariants of pairs of $n\times n$ matrices under simultaneous conjugation. By the celebrated results of
Procesi~\cite{P} and Razmyslov~\cite{R}, this algebra $C_{n2}$ is finitely generated by the traces of words in generic matrices and all relations between them follow from the Cayley--Hamilton theorem.

More generally, let $C_{nd}$ be the algebra of invariants of $d$-tuples of $n\times n$ matrices under the simultaneous conjugation. An explicit presentation by generators and relations is known only for $C_{2d}$ with any $d$, $C_{32}$, $C_{33}$ and $C_{42}$ (see~\cite{EGT} and the references therein). For larger matrices much less is known, even for pairs. A minimal generating set of $C_{52}$ consists of $173$ elements~\cite{D} and its defining relations are not known, while for $C_{62}$ only the Hilbert series is known~\cite{D,EGT}. Therefore, it is natural to study the refinement of the Procesi--Razmyslov theory for subvarieties of pairs of matrices to find explicit presentations.

The variety of anti-commuting pairs of matrices
\begin{equation*}
  \mathcal{Z}_n=\{(X,Y)\in\mathcal{M}_n(\mathbb{C})\times\mathcal{M}_n(\mathbb{C})\mid XY=-YX\}
\end{equation*}
is introduced by Chen and Wang~\cite{CW}. The points of $\mathcal{Z}_n$ are in one-to-one correspondence with the representations of dimension $n$ of the algebra
$\mathbb{C}\langle x,y\rangle/(xy+yx)$ of skew-polynomials in two variables. Two pairs are simultaneously conjugate if and only if the corresponding representations are isomorphic. For the algebra of polynomials $\mathbb{C}[x,y]$ the same role is played by the commuting variety of pairs of matrices, which is known to be irreducible~\cite{Ge,MT}. Both algebras belong to the family of the quantum planes $\mathbb{C}\langle x,y\rangle/(xy-qyx)$, and they correspond to $q=1$ and $q=-1$. In contrast, the variety of anti-commuting matrices is highly reducible and its irreducible components were established in~\cite{CW}. In the same work, the authors establish  the canonical forms of generic pairs in each of the components. 

Following the terminology of the first author~\cite{T25}, we refer to the GIT quotient $\mathcal{Z}_n/\!/\GL_n(\mathbb{C})$ as the invariant anti-commuting variety, since
its coordinate ring is the algebra of invariants $\mathbb{C}[\mathcal{Z}_n]^{\GL_n(\mathbb{C})}$. Its points correspond to the closed orbits, and hence, to the isomorphism classes of $n$-dimensional semisimple representations of the algebra of skew-polynomials. The restriction of invariants to $\mathcal{Z}_n$ gives a surjection
$C_{n2}\twoheadrightarrow\mathbb{C}[\mathcal{Z}_n/\!/\GL_n(\mathbb{C})]$. Many of the trace generators of $C_{n2}$ vanish on $\mathcal{Z}_n$, and this makes it possible to find explicit presentations for larger $n$.

A set of generators of the coordinate ring $\mathbb{C}[\mathcal{Z}_n/\!/\GL_n(\mathbb{C})]$ is found in~\cite{T25} for every $n$. For $n\le5$, this set is shown to be minimal and all defining relations are obtained in the same work. The algorithm for establishing the defining relations is as follows: the trace of $(X+tY)^k$ with a formal variable $t$ is  computed in two different ways, and the comparison of the coefficients at the corresponding powers of $t$ produces relations. For $n=5$ this procedure is not enough and the missing relation is obtained in the same way by considering $\Tr(X^2+tY)^6$. It is not known in general whether such expansions give all the defining relations~\cite[Section~3.4]{T25}. The presentations for $n\le5$ were used in~\cite{T26a} to find optimal homogeneous systems of
parameters.

There are several reasons to move to matrices of size six. While an explicit presentation of $C_{62}$ is not known, for anti-commuting pairs of the same size we find a complete one, with fifteen generators and $28$ relations. Furthermore, the generating set contains three mixed traces $\Tr(X^2Y^2)$, $\Tr(X^4Y^2)$ and $\Tr(X^2Y^4)$ for the first time, while for $n=4$ and $n=5$ there is only one. The minimality of the generating set for $n=6$ was proved in~\cite{N26} by the second author (under the name L.~Navruzova). There an expression for the mixed trace $\Tr(X^4Y^4)$ is obtained, but no relation between the generators is found. In this work applying the algorithm of~\cite{T25} to the case $n=6$, we find the defining relations of $\mathbb{C}[\mathcal{Z}_6/\!/\GL_6(\mathbb{C})]$ in Theorem~\ref{thm:main}. The ideal of relations between the fifteen generators is minimally generated by $28$ polynomials of degrees from $7$ to $12$. For comparison, for $n=5$ there are eleven generators and $15$ relations~\cite{T25}, while the algebra $C_{42}$ has $32$ generators and $105$ relations~\cite{EGT}. The relations are derived explicitly in Section~\ref{sec:main}. As suspected, the expansions of $\Tr(X+tY)^k$ alone are not sufficient anymore and the missing relations are established by considering $\Tr(X^2+tY)^7$ and, symmetrically,  $\Tr(Y^2+tX)^7$. To show that there are no other relations, we make use of \texttt{Macaulay2}~\cite{GS}: the ideal generated by the obtained relations is radical and the variety it defines has sixteen irreducible components of dimension six, as expected by~\cite{CW}.

As an application of having the full description of the algebra of invariants, we find minimal separating sets of invariants of $\mathcal{Z}_6$ in Section~\ref{sec:sep}. A set of invariants is called separating if it distinguishes the closed orbits. In practice, such a set can be smaller than the original set of generators. Minimal separating sets of matrix invariants were studied by Lopatin and his coauthors~\cite{CL,FL,L}. We establish that for $n\le5$ the minimal set of generators of~\cite{T25} is in fact a minimal separating set. The case $n=6$ is the first deviation from this phenomenon as one of the generators becomes unnecessary for separating the orbits. Namely, in Theorem~\ref{thm:sep} we establish that one may omit either $\Tr(X^2Y^4)$ or $\Tr(X^4Y^2)$, but not both of them, while keeping the other generators.

The last section is dedicated to the search for a homogeneous system of parameters that is optimal in the sense of Kemper~\cite{K}. The  elements of a homogeneous system of parameters are often called primary invariants, and the system is optimal if it minimizes  either the sum or the product of the degrees of its elements. For the cases $n\leq 5$ this task is done in~\cite{T26a}. In Theorem~\ref{thm:hsop} we extend this result to $n=6$. The system that we
find has the degrees $2, 4, 4, 6, 6, 10$, and the corresponding Hironaka decomposition has
the smallest possible rank, which is equal to $3694$. As a consequence, this ring is once again Cohen--Macaulay, which poses the natural question whether all these rings are Cohen--Macaulay for any matrix size $n$. We leave it for future investigation. 

\section{Preliminaries}

Let us recall the facts from the original work of Chen and Wang~\cite{CW} that are used below. For every triple $(p,m,r)$ of non-negative integers that partition the dimension as $2p+m+r=n$, they found an irreducible subvariety $\mathcal{Z}_{p,m,r}$ of
$\mathcal{Z}_n$. Furthermore, the anti-commuting variety $\mathcal{Z}_n$ is the union of these subvarieties. In each of these irreducible subvarieties $\mathcal{Z}_{p,m,r}$ they found a canonical form of a generic pair $(X,Y)$ under simultaneous conjugation. In this form $X$ is a diagonal matrix and $Y$ is a block-diagonal matrix with $p$ blocks of size two, and each of these blocks has two independent non-zero entries $b_i$ and $c_i$. Altogether, this form has
$n+p$ parameters, while the image of $\mathcal{Z}_{p,m,r}$ in the GIT quotient
$\mathcal{Z}_n/\!/\GL_n(\mathbb{C})$ is established to have dimension $n$. In fact, the class of the matrix pair depends on the parameters $b_i$ and $c_i$ only through their product, which suggests  a canonical form with exactly $n$ parameters, obtained in~\cite{T25}. Thus, a generic pair in $\mathcal{Z}_{p,m,r}$ is conjugate to a pair of the form
\begin{equation}\label{eq:canon}
\begin{gathered}
  X=\operatorname{diag}(a_1,-a_1,\dots,a_p,-a_p,a_{p+1},\dots,a_{p+m},\underbrace{0,\dots,0}_{r}),\\
Y=\operatorname{diag}\Bigl(\begin{pmatrix}0&b_1\\ b_1&0\end{pmatrix},\dots,
     \begin{pmatrix}0&b_p\\ b_p&0\end{pmatrix},\underbrace{0,\dots,0}_{m},b_{p+1},\dots,b_{p+r}\Bigr),
\end{gathered}
\end{equation}
where $a_i$ and $b_i$ are generic non-zero parameters. The total number of parameters is now $2p+m+r=n$ and the classes of the pairs~\eqref{eq:canon} form a dense subset of the image of $\mathcal{Z}_{p,m,r}$ in $\mathcal{Z}_n/\!/\GL_n(\mathbb{C})$.
The most important consequence is that a polynomial relation between traces of products of $X$ and $Y$ holds on the whole variety $\mathcal{Z}_n$ as soon as it holds for all pairs~\eqref{eq:canon}.

The invariant anti-commuting variety of two $n\times n$ matrices has as many irreducible components as there are non-negative integer triples $(p,m,r)$ with  $2p+m+r=n$. All of the irreducible components  are of dimension $n$. For $n=6$ there are sixteen irreducible components, corresponding to the triples
\begin{equation}\label{triples}
\begin{gathered}
(0,6,0),\ (0,5,1),\ (0,4,2),\ (0,3,3),\ (0,2,4),\ (0,1,5),\ (0,0,6),\ (1,4,0),\\
(1,3,1),\ (1,2,2),\ (1,1,3),\ (1,0,4),\ (2,2,0),\ (2,1,1),\ (2,0,2),\ (3,0,0).
\end{gathered}    
\end{equation}
We apply the following principle as in  \cite[Remark~2.2]{T25} to the invariant anti-commuting variety $\mathcal{Z}_6/\!/\GL_6(\mathbb{C})$, embedded into an affine space by a generating set of its coordinate ring, and to the ideal $I$ generated by the relations that we find between these generators.

\begin{remark}\label{rem:principle}
Let $\mathcal{X}$ be a closed subscheme of an affine space and let $I$ be a radical ideal such that $\mathcal{X}\subseteq V(I)$ and such that $\mathcal{X}$ and $V(I)$ have the same number of irreducible components in each dimension. Then $\mathcal{X}=V(I)$, and in particular $\mathcal{X}$ is reduced. 
\end{remark}

From now on $(X,Y)$ is an anti-commuting pair of matrices of size $n$ unless indicated otherwise.

\begin{proposition}[{\cite[Proposition~3.1]{T25}}]\label{prop:odd}
If $i$ and $j$ are positive integers and $i$ or $j$ is odd, then $\Tr(X^iY^j)=0$.
\end{proposition}

In \cite{T25} the following is  established: 
\begin{equation}\label{eq:det}
  \Tr(Y^{2j+1})\det(X)=0,\qquad j\ge0,
\end{equation}
and symmetrically $\Tr(X^{2i+1})\det(Y)=0$. Furthermore, 
\begin{gather}
  (X+tY)^{2m}=\sum_{i=0}^{m}\binom{m}{i}t^{2i}X^{2m-2i}Y^{2i},\qquad m\ge1,\label{eq:even}\\
  \Tr\bigl((X+tY)^{m}\bigr)=\Tr(X^{m})+t^{m}\Tr(Y^{m}),\qquad m \text{ odd}.\label{eq:odd}
\end{gather}

The goal of the next section is to find the defining relations among the set of fifteen generators of $\mathbb{C}[\mathcal{Z}_6/\!/\GL_6(\mathbb{C})]$: 
\begin{equation}\label{temp-variables}
  \Tr(X),\dots,\Tr(X^6),\, \Tr(Y),\dots,\Tr(Y^6),\, \Tr(X^2Y^2),\, \Tr(X^4Y^2),\, \Tr(X^2Y^4).
\end{equation}
The generating set is known for general $n$ from~\cite[Theorem~3.1]{T25}, and its minimality for $n=6$ is proved in~\cite[Theorem~3.1]{N26}.

The generators~\eqref{temp-variables} are bihomogeneous. Namely, the two components of a bidegree count the occurrences of $X$ and of $Y$, making  $\Tr(X^i)$, $\Tr(Y^i)$, $\Tr(X^2Y^2)$, $\Tr(X^4Y^2)$, $\Tr(X^2Y^4)$ of  bidegrees $(i,0)$, $(0,i)$, $(2,2)$, $(4,2)$, $(2,4)$.  All relations in the next section are bihomogeneous, and for a relation of bidegree $(a,b)$ by the total degree we refer to the number $a+b$. The swap between $X$ and $Y$ trivially extends to the set of generators and the image of a relation under this change is called its symmetric counterpart.

\section{Description of \texorpdfstring{$\mathbb{C}[\mathcal{Z}_6/\!/\GL_6(\mathbb{C})]$}{C[Z6//GL6(C)]}}\label{sec:main}

From what is known in the cases $n=3,4,5$ of~\cite{T25}, it is more convenient to use instead of the generators~\eqref{temp-variables} the ones that appear as coefficients of the Cayley--Hamilton theorem. Following~\cite{N26}, we use the following generators
\begin{equation}\label{eq:gens}
  x_1,\ x_2,\ x_3,\ x_4,\ x_5,\ x_6,\ y_1,\ y_2,\ y_3,\ y_4,\ y_5,\ y_6,\ w,\ u,\ v,
\end{equation}
where $w=\Tr(X^2Y^2)$, $u=\Tr(X^4Y^2)$, $v=\Tr(X^2Y^4)$ and
\begin{equation}\label{eq:xi}
\begin{aligned}
  x_1&=\Tr(X),\qquad x_2=\tfrac12\bigl(\Tr(X^2)-\Tr(X)^2\bigr),\\
  x_3&=\tfrac16\bigl(\Tr(X)^3-3\Tr(X^2)\Tr(X)+2\Tr(X^3)\bigr),\\
  x_4&=-\tfrac1{24}\bigl(\Tr(X)^4-6\Tr(X^2)\Tr(X)^2+3\Tr(X^2)^2\\
     &\qquad\quad +8\Tr(X^3)\Tr(X)-6\Tr(X^4)\bigr),\\
  x_5&=\tfrac1{120}\bigl(\Tr(X)^5-10\Tr(X)^3\Tr(X^2)+15\Tr(X)\Tr(X^2)^2\\
     &\qquad\quad +20\Tr(X)^2\Tr(X^3)-20\Tr(X^2)\Tr(X^3)\\
     &\qquad\quad -30\Tr(X)\Tr(X^4)+24\Tr(X^5)\bigr),\\
  x_6&=-\det(X),
\end{aligned}
\end{equation}
with similar expressions for $y_1,\dots,y_6$. The reason for introducing~\eqref{eq:xi} is to write the Cayley--Hamilton theorem for the matrix $X$ as follows: 
\begin{equation}\label{eq:CH}
X^6=x_1X^5+x_2X^4+x_3X^3+x_4X^2+x_5X+x_6I.
\end{equation}
The notations  $x_1,\dots,x_5$ agree with the ones introduced in~\cite[(35)]{T25} for $n=5$.

Note that in each of the first five equations in~\eqref{eq:xi} the trace of the highest power of $X$ appears linearly, making it possible to solve them successively in terms of $x_i$'s. Hence, we can write them in the form of Newton's identities
\begin{equation}\label{eq:newton}
  \Tr(X^k)=x_1\Tr(X^{k-1})+x_2\Tr(X^{k-2})+\dots+x_{k-1}\Tr(X)+kx_k,\qquad 1\le k\le6,
\end{equation}
where for $k=6$ we have the trace of~\eqref{eq:CH}. The same equalities  hold analogously for $\Tr(Y^k)$ in terms of $y_i$. The traces of the powers higher than six are derived by multiplying~\eqref{eq:CH} by powers of the matrix and considering the trace.

Using our notations, relation~\eqref{eq:det} yields $x_6y_1=0$,  $x_6y_3=0$ and $x_6y_5=0$. Together with the symmetric relations
we get
\begin{equation}\label{eq:first}
  x_1y_6=0,\quad x_3y_6=0,\quad x_5y_6=0,\quad x_6y_1=0,\quad x_6y_3=0,\quad x_6y_5=0.
\end{equation}

Let us express the mixed traces of even powers through the generators, since in the other cases they are zero by  Proposition~\ref{prop:odd}. Multiplying~\eqref{eq:CH} by $X^{2i-6}Y^{2j}$ and taking the trace, we obtain for
$i\ge3$ and $j\ge1$
\begin{equation}\label{eq:trrec}
  \Tr(X^{2i}Y^{2j})=x_2\Tr(X^{2i-2}Y^{2j})+x_4\Tr(X^{2i-4}Y^{2j})+x_6\Tr(X^{2i-6}Y^{2j}),
\end{equation}
and symmetrically for $j\geq 3$ with $y_i$'s replacing $x_i$'s.  Moreover, using Newton's identities~\eqref{eq:newton} for $X$ and canceling terms using the relations~\eqref{eq:first} we get
\begin{equation*}
\begin{gathered}
  y_6\Tr(X^2)=2x_2y_6,\qquad y_6\Tr(X^4)=2(x_2^2+2x_4)y_6,\\
  y_6\Tr(X^6)=2(x_2^3+3x_2x_4+3x_6)y_6.
\end{gathered}
\end{equation*}
For instance, we have the following mixed traces in terms of the generators~\eqref{eq:gens} and $\Tr(X^4Y^4)$: 
\begin{equation*}
\begin{aligned}
  \Tr(X^2Y^6)&=vy_2+wy_4+2x_2y_6,\\
  \Tr(X^4Y^6)&=y_2\Tr(X^4Y^4)+uy_4+2(x_2^2+2x_4)y_6.
\end{aligned}
\end{equation*} 
Although the expression of  $\Tr(X^4Y^4)$ in terms of the generators is known~\cite{N26}, we give another shorter presentation in~\eqref{eq:q} below.

\subsection{\texorpdfstring{Relations coming from $(X+tY)^k$}{Relations coming from (X+tY)\textasciicircum k}} In this subsection we establish the relations as a result of computation of the traces of the powers of $M=X+tY$ in two different ways.

First, from~\eqref{eq:even} and~\eqref{eq:odd} we get the following for every $k\ge1$:
\begin{equation}\label{eq:binom}
  \Tr(M^k)=
  \begin{cases}
    \Tr(X^k)+t^k\Tr(Y^k), & \text{if $k$ is odd},\\[4pt]
    \displaystyle\sum_{i=0}^{k/2}\binom{k/2}{i}t^{2i}\Tr(X^{k-2i}Y^{2i}), & \text{if $k$ is even}.
  \end{cases}
\end{equation}
In particular,
\begin{equation}\label{eq:M16}
\begin{aligned}
  \Tr(M)&=x_1+ty_1, & \Tr(M^2)&=\Tr(X^2)+t^2\Tr(Y^2),\\
  \Tr(M^3)&=\Tr(X^3)+t^3\Tr(Y^3), & \Tr(M^4)&=\Tr(X^4)+2t^2w+t^4\Tr(Y^4),\\
  \Tr(M^5)&=\Tr(X^5)+t^5\Tr(Y^5), & \Tr(M^6)&=\Tr(X^6)+3t^2u+3t^4v+t^6\Tr(Y^6).
\end{aligned}
\end{equation}

Now consider $M^6=c_1M^5+c_2M^4+c_3M^3+c_4M^2+c_5M+c_6I$ the Cayley--Hamilton theorem for the matrix $M$. Using the Newton identities~\eqref{eq:newton} for the matrix $M$
\[
  kc_k=\Tr(M^k)-c_1\Tr(M^{k-1})-c_2\Tr(M^{k-2})-\dots-c_{k-1}\Tr(M),\qquad 1\le k\le6,
\]
together with the values of the traces~\eqref{eq:M16}, we successively obtain 
\begin{equation}\label{eq:ci}
\begin{aligned}
  c_1&=x_1+ty_1,\\
  c_2&=x_2-tx_1y_1+t^2y_2,\\
  c_3&=x_3-tx_2y_1-t^2x_1y_2+t^3y_3,\\
  c_4&=x_4-tx_3y_1+t^2\Bigl(\frac{w}{2}-x_2y_2\Bigr)-t^3x_1y_3+t^4y_4,\\
  c_5&=x_5-tx_4y_1-t^2\Bigl(\frac{wx_1}{2}+x_3y_2\Bigr)-t^3\Bigl(\frac{wy_1}{2}+x_2y_3\Bigr)-t^4x_1y_4+t^5y_5,\\
  c_6&=x_6-tx_5y_1+t^2\Bigl(\frac{u}{2}-\frac{wx_2}{2}-x_4y_2\Bigr)+t^3\Bigl(\frac{wx_1y_1}{2}-x_3y_3\Bigr)\\
     &\quad+t^4\Bigl(\frac{v}{2}-\frac{wy_2}{2}-x_2y_4\Bigr)-t^5x_1y_5+t^6y_6.
\end{aligned}
\end{equation}
Therefore, we have another way of computing $\Tr((X+tY)^k)$ for every $k\ge7$ in terms of the generators~\eqref{eq:gens}  and a formal variable $t$:
\begin{equation}\label{eq:trM}
  \Tr(M^k)=c_1\Tr(M^{k-1})+c_2\Tr(M^{k-2})+\dots+c_6\Tr(M^{k-6}).
\end{equation}
Finally, substituting~\eqref{eq:binom} into the right-hand side of~\eqref{eq:trM}, we obtain a polynomial in $t$ with coefficients expressed through the generators~\eqref{eq:gens}. Comparing its coefficient at $t^j$ with that in~\eqref{eq:binom}, we get a relation of bidegree $(k-j,j)$. The interchange of $X$ and $Y$ takes the coefficient at $t^j$ to the coefficient at $t^{k-j}$, and therefore it is enough to consider the case $j\ge\frac k2$. 

Let us illustrate it once for $k=7$ and  skip the routine calculations for the higher relations for $8\leq k \leq 12$.  

Substituting~\eqref{eq:ci} and~\eqref{eq:M16} into~\eqref{eq:trM}, replacing the expression 
\[ x_1\Tr(X^{6})+x_2\Tr(X^{5})+\dots+x_{5}\Tr(X^2)+x_6\Tr(X)
\]
with $\Tr(X^7)$, and symmetrically for $\Tr(Y^7)$ we obtain 
\begin{equation*}
\begin{aligned}
\Tr(M^7)&=\Tr(X^7)+7x_6y_1t+\tfrac72\bigl(ux_1+wx_3+2x_5y_2\bigr)t^2\\
  &\quad+\tfrac72\bigl((u-x_2w)y_1+2x_4y_3\bigr)t^3+\tfrac72\bigl(x_1(v-wy_2)+2x_3y_4\bigr)t^4\\  &\quad+\tfrac72\bigl(vy_1+wy_3+2x_2y_5\bigr)t^5+7x_1y_6t^6+\Tr(Y^7)t^7.
\end{aligned}
\end{equation*}

However, by~\eqref{eq:binom} we have $\Tr(M^7)=\Tr(X^7)+t^7\Tr(Y^7)$. Therefore, comparing the coefficients at the corresponding powers of $t$, we see that the following polynomials of total degree seven, together with their symmetric counterparts, must vanish (their bidegrees are indicated on the left):
\begin{align}\label{deg:7}
  (1,6)&\quad x_1y_6, \nonumber\\ 
  (2,5)&\quad vy_1 + wy_3 + 2x_2y_5, \\
  (3,4)&\quad x_1(v - wy_2) + 2x_3y_4.\nonumber
\end{align}  
With a similar technique, if we consider degree eight, we obtain the relation 
\begin{align}
  (3,5)&  \quad   (x_1x_2+x_3)y_5=0.\label{eq:r35}
\end{align}
Note that in the case of bidegree $(4,4)$ we do not get a relation. Indeed, the coefficients at $t^4$ on both sides of the equation are $6\Tr(X^4Y^4)$ and \begin{align*}
  &w^2+4x_2v+4uy_2-4x_2wy_2+8x_4y_4\\
  &\quad+\tfrac12x_1\bigl(x_1(v-wy_2)+2x_3y_4\bigr)+\tfrac12y_1\bigl((u-x_2w)y_1+2x_4y_3\bigr),
\end{align*}
where the last two summands vanish by~\eqref{deg:7} and its symmetric counterpart. Hence, we get 
\begin{equation}\label{eq:q}
  6\Tr(X^4Y^4)=w^2+4x_2v+4uy_2-4x_2wy_2+8x_4y_4.
\end{equation}

Formula~\eqref{eq:q} is a shorter presentation of the expression given in~\cite[Theorem~4.1]{N26}. The right-hand sides of the two expressions differ by $4x_1\bigl(x_1(v-wy_2)+2x_3y_4\bigr)+4y_1\bigl((u-x_2w)y_1+2x_4y_3\bigr)$, which is equal to zero.

From now on using~\eqref{eq:trrec} and~\eqref{eq:q} we can reduce any mixed trace into a polynomial in the generators. The following statement is a consequence of a straightforward application of the algorithm mentioned above for higher degrees. 

\begin{proposition}\label{prop:911}
The following relations hold, together with their symmetric counterparts
(their bidegrees are indicated
on the left):
\begin{align*}
  (2,7)&\quad v(y_1y_2 + y_3) + w(y_1y_4 + y_5) + 2x_2y_1y_6, \\
  (3,6)&\quad x_3y_6, \\
  (4,5)&\quad (u - x_2w - 2x_4y_2)y_3 + 2x_4(y_1y_4 + y_5), \\
  (4,6)&\quad 3wv - 2w^{2}y_2 - 2x_2vy_2 + 2x_2wy_2^{2} - 2uy_2^{2} - 6uy_4 - 4x_4y_2y_4 \\*
  &\qquad - 12x_2^{2}y_6 - 36x_4y_6, \\
  (2,9)&\quad (v - wy_2 - 2x_2y_4)y_5 + (wy_1 + 2x_2y_3)y_6, \\
  (4,7)&\quad (u - x_2w - 2x_4y_2)y_5 + 2x_4y_1y_6, \\
  (5,6)&\quad x_5y_6, \\
  (4,8)&\quad 3v^{2} - 6wvy_2 + 3w^{2}y_2^{2} + w^{2}y_4 - 8x_2vy_4 + 8x_2wy_2y_4 - 2uy_2y_4 \\*
  &\qquad - 16x_4y_4^{2} + 12x_2wy_6 - 18uy_6 + 12x_2^{2}y_2y_6 + 48x_4y_2y_6,
\\    (5,5)&\quad (x_1x_4 + x_5)y_5, \\
  (6,6)&\quad w^{3} - 2x_2wv + 6uv + 2x_2w^{2}y_2 - 8wuy_2 - 16x_4wy_4 - 12x_2uy_4 \\*
  &\qquad - 24x_6y_2y_4 - 24x_2^{3}y_6 - 96x_2x_4y_6 - 216x_6y_6.
\end{align*} 
\end{proposition}

For $n\le4$ the relations obtained by expanding $\Tr(X+tY)^k$ in two different ways are sufficient~\cite{T25}. For $n=5$ this is no longer true, and the missing relation was found in~\cite{T25} from the expansion of $\Tr(X^2+tY)^6$ in bidegree $(4,4)$. In the case of $n=6$ we found that there is no need to search for any higher degree relations, and one relation is missing in bidegree $(4,5)$, with its symmetric counterpart.

\subsection{\texorpdfstring{Relations coming from $(X^2+tY)^k$}{Relations coming from (X\textasciicircum 2+tY)\textasciicircum k}}

The coefficient at $t^j$ of $\Tr(X^2+tY)^k$ has bidegree
$(2k-2j,j)$, and for $k=7$ and $j=5$ this is again $(4,5)$. In this way we obtain a second relation of the same bidegree.

\begin{proposition}
The following relation holds, together with its symmetric counterpart:
\begin{equation}\label{eq:r45b}
  w^2y_1+2uy_3+4x_2^2y_5+16x_4y_5=0.
\end{equation}
\end{proposition}

\begin{proof}
Let $N=X^2+tY$. Since $X^2$ and $Y$ commute, for every $k\ge1$ we have
\begin{equation*}
  \Tr(N^k)=\sum_{j=0}^{k}\binom{k}{j}t^j\Tr(X^{2k-2j}Y^j).
\end{equation*}
 For instance,
\[
\begin{aligned}
  \Tr(N)&=\Tr(X^2)+ty_1,\\
  \Tr(N^2)&=\Tr(X^4)+t^2\Tr(Y^2),\\
  \Tr(N^3)&=\Tr(X^6)+3t^2w+t^3\Tr(Y^3),\\
  \Tr(N^4)&=\Tr(X^8)+6t^2u+t^4\Tr(Y^4),\\
  \Tr(N^5)&=\Tr(X^{10})+10t^2\Tr(X^6Y^2)+5t^4v+t^5\Tr(Y^5),\\
  \Tr(N^6)&=\Tr(X^{12})+15t^2\Tr(X^8Y^2)+15t^4\Tr(X^4Y^4)+t^6\Tr(Y^6).
\end{aligned}
\]
Note that the coefficient at $t^5$ of $\Tr(N^7)$ is $21\Tr(X^4Y^5)$, which is equal to zero by
Proposition~\ref{prop:odd}. On the other hand, let $d_1,\dots,d_6$ be the coefficients of the Cayley--Hamilton theorem for
the matrix $N$ so that
\begin{equation}\label{eq:trN}
\Tr(N^7)=d_1\Tr(N^6)+d_2\Tr(N^5)+\dots+d_6\Tr(N).
\end{equation}
Let us compute the coefficient at $t^5$ of the right-hand side. Assuming that $e_1,\dots,e_6$ are the coefficients of the Cayley--Hamilton theorem for the matrix $X^2$. We will only need 
$e_1=\Tr(X^2)$ and $e_2=\frac12\bigl(\Tr(X^4)-\Tr(X^2)^2\bigr)$. Using~\eqref{eq:newton} for the matrix $N$, we find successively
\[
\begin{aligned}
  d_1&=e_1+ty_1,\\
  d_2&=e_2-te_1y_1+t^2y_2,\\
  d_3&=e_3-te_2y_1+t^2(w-e_1y_2)+t^3y_3,\\
  d_4&=e_4-te_3y_1+t^2\bigl(\tfrac32u-e_1w-e_2y_2\bigr)-t^3(wy_1+e_1y_3)+t^4y_4,\\
  d_5&=\ldots-t^3\bigl(\tfrac32uy_1-e_1wy_1+e_2y_3\bigr)+t^4(v-wy_2-e_1y_4)+t^5y_5,\\
  d_6&=\ldots+t^4\bigl(\tfrac52\Tr(X^4Y^4)-\tfrac12w^2-e_1(v-wy_2)-\tfrac32uy_2-e_2y_4\bigr)\\
     &\qquad\ -t^5(vy_1+wy_3+e_1y_5)+t^6y_6,
\end{aligned}
\]
where the dots denote the terms with the lower powers of $t$, which do not contribute to the coefficient at $t^5$ in~\eqref{eq:trN}. Thus the six products of the right-hand side of~\eqref{eq:trN} contribute to this coefficient by adding
\begin{align*}
  &15y_1\Tr(X^4Y^4),\\
  &e_2\Tr(Y^5)-5e_1vy_1,\\
  &6uy_3-e_2y_1\Tr(Y^4),\\
  &\bigl(\tfrac32u-e_1w-e_2y_2\bigr)\Tr(Y^3)-3w(wy_1+e_1y_3),\\
  &y_5\Tr(X^4)-\bigl(\tfrac32uy_1-e_1wy_1+e_2y_3\bigr)\Tr(Y^2),\\
  &\bigl(\tfrac52\Tr(X^4Y^4)-\tfrac12w^2-e_1(v-wy_2)-\tfrac32uy_2-e_2y_4\bigr)y_1-e_1(vy_1+wy_3+e_1y_5),
\end{align*}
respectively. Using~\eqref{eq:newton} for the matrix $Y$ and also $\Tr(X^4)-e_1^2=2e_2$, the sum of these expressions simplifies to
\[
  \tfrac72\bigl(5y_1\Tr(X^4Y^4)-w^2y_1+3uy_3-2e_1(vy_1+wy_3)+2e_2y_5\bigr).
\]
By the above, this expression is zero. Now, \eqref{deg:7} allows us to  replace
$vy_1+wy_3$ by $-2x_2y_5$. Moreover, $e_1=x_1^2+2x_2$ and $e_2=2x_4-x_2^2+2x_1x_3$, so that by~\eqref{eq:r35}
\[
  (2x_2e_1+e_2)y_5=(3x_2^2+2x_4)y_5+2x_1(x_1x_2+x_3)y_5=(3x_2^2+2x_4)y_5.
\]
Therefore, we obtain
\[
  5y_1\Tr(X^4Y^4)=w^2y_1-3uy_3-2(3x_2^2+2x_4)y_5.
\]
Substituting~\eqref{eq:q} for $\Tr(X^4Y^4)$ and using \eqref{deg:7}, its symmetric counterpart and the relation of bidegree $(4, 5)$ from Proposition~\ref{prop:911}, we obtain~\eqref{eq:r45b}. Symmetrically, the expansion of $\Tr(Y^2 + tX)^7$ yields its symmetric counterpart. 
\end{proof}

Note that relation~\eqref{eq:r45b} is not a consequence of the relations found before. Indeed, it contains the monomial $w^2y_1$, while no polynomial of bidegree $(4,5)$ in the ideal generated by the previous relations contains this monomial. Now we are ready to describe the coordinate ring.

In total, we have found fifteen relations, which are~\eqref{deg:7}, \eqref{eq:r35}, the relations of Proposition~\ref{prop:911} and~\eqref{eq:r45b}. The relation of bidegree $(5,5)$ is not symmetric. However, its symmetric counterpart is not necessary since their difference follows from the relations of lower degrees. The same is true about the relation of bidegree $(6,6)$. Adding the symmetric counterparts of the other thirteen relations, we obtain $28$ polynomials.

\begin{theorem}\label{thm:main}
The coordinate ring of the invariant anti-commuting variety of two $6\times6$ matrices is $\mathbb{C}[x_1,\dots,x_6,y_1,\dots,y_6,w,u,v]/I$, where the ideal $I$ is minimally generated by the $28$ polynomials above.
\end{theorem}

\begin{proof}
The generators of the ideal $I$ vanish on $\mathcal{Z}_6/\!/\GL_6(\mathbb{C})$ by construction. In \texttt{Macaulay2}~\cite{GS} we verify in a few seconds that $I$ is a radical ideal of dimension six and find its minimal primes:
\begin{Verbatim}[samepage=true,fontsize=\small,frame=single,xleftmargin=1cm,xrightmargin=1cm]
R = QQ[x1,x2,x3,x4,x5,x6,w,u,v,y1,y2,y3,y4,y5,y6, 
        Degrees => {1,2,3,4,5,6,4,6,6,1,2,3,4,5,6}];
I = ideal( ... );            -- the 28 polynomials
dim I                        -- 6
radical I == I               -- true
P = minimalPrimes I;
#P                           -- 16
apply(P, codim)              -- {9, 9, ..., 9}
numcols mingens I            -- 28
\end{Verbatim}
The code verifies that the variety defined by $I$ decomposes into sixteen irreducible components, each of dimension six, corresponding to the sixteen triples~\eqref{triples}. 
Note that the computation is made over $\mathbb{Q}$, and a prime ideal over $\mathbb{Q}$ does not always remain prime over $\mathbb{C}$. In our case the sixteen ideals remain prime, since the irreducible components of $\mathcal{Z}_6/\!/\GL_6(\mathbb{C})$ are the closures of the sets of the classes of the pairs~\eqref{eq:canon}, and thus they are defined over $\mathbb{Q}$. Therefore, by Remark~\ref{rem:principle}, $I$ is the ideal of all relations between the generators~\eqref{eq:gens} and the description is final.

In fact, when we first built the ideal $I$ using the algorithm described in Section~\ref{sec:main}, it contained more relations. Then we used the command \texttt{mingens} that returned $28$ generators. Since $I$ is bihomogeneous, all its minimal bihomogeneous generating sets have the same number of elements, which shows that the relations of the theorem indeed form a minimal generating set. By Remark~\ref{rem:principle}, the coordinate
ring $\mathbb{C}[\mathcal{Z}_6/\!/\GL_6(\mathbb{C})]$ is reduced.
\end{proof}

We also made an additional check in \texttt{Macaulay2}. Each of the $28$ defining relations vanishes on all pairs~\eqref{eq:canon} for every triple $(p,m,r)$. This confirms the validity of our defining relations and excludes typographical errors.

\section{Separating invariants}\label{sec:sep}

Having the full description of the coordinate ring in Theorem~\ref{thm:main} allows us to find out which of the generators are needed to distinguish the points of $\mathcal{Z}_6/\!/\GL_6(\mathbb{C})$. Following the standard notations in the invariant theory, we call a subset $S$ of $\mathbb{C}[\mathcal{Z}_n/\!/\GL_n(\mathbb{C})]$ separating if for any two anti-commuting pairs at which some invariant takes different values there is an element of $S$ that takes different values at these pairs. Since the points of $\mathcal{Z}_n/\!/\GL_n(\mathbb{C})$ are in one-to-one correspondence with the closed orbits, this concludes that the elements of $S$ distinguish the closed $\GL_n(\mathbb{C})$-orbits of anti-commuting pairs. A separating set is called minimal if it is minimal with respect to inclusion among the separating sets. 

Every generating set is separating. This follows from every invariant being a polynomial in the generators, which forces every invariant to take the same values at two pairs whenever all these generators take the same values at two pairs.  A separating set does not have to generate the algebra, and it can be smaller than a minimal generating set, as we will see in Theorem~\ref{thm:sep}(ii) below.

Establishing minimal separating sets for several algebras of matrix invariants is a popular topic in invariant theory, see for instance~\cite{CL,FL,L}. The next statement establishes that the generators of $\mathbb{C}[\mathcal{Z}_n/\!/\GL_n(\mathbb{C})]$ constitute a minimal separating set for $n\le5$, and that $n=6$ is the first case in which this is no longer true.

\begin{theorem}\label{thm:sep}
\begin{enumerate}
  \item[(i)] For $n\le5$ the minimal generating set of $\mathbb{C}[\mathcal{Z}_n/\!/\GL_n(\mathbb{C})]$
  from~\cite[Theorem~3.1]{T25} is a minimal separating set.
  \item[(ii)] For $n=6$ among the generators~\eqref{eq:gens} the two subsets 
  \[
    x_1,\dots,x_6,\ y_1,\dots,y_6,\ w,\ u\qquad\text{and}\qquad x_1,\dots,x_6,\ y_1,\dots,y_6,\ w,\ v
  \]
  form the only minimal separating sets.    
\end{enumerate}
\end{theorem}

\begin{proof}
First, let us establish which generators are not allowed to be removed. The generating set of~\cite[Theorem~3.1]{T25} consists of $\Tr(X^k)$ and $\Tr(Y^k)$ with $1\le k\le n$ and, additionally for $n=4$ and $n=5$, of $\Tr(X^2Y^2)$. Every generator except $\Tr(X),\dots,\Tr(X^n)$ vanishes at the pairs $(X,0)$, and these $n$ traces are free to take any arbitrary values. Therefore none of the traces $\Tr(X^k)$ can be omitted. Analogously, none of the traces $\Tr(Y^k)$ can be omitted either. The same argument applies to the generators $x_1,\dots,x_6$ and $y_1,\dots,y_6$ for $n=6$.

Let $n=4$ or $n=5$. Consider the pairs~\eqref{eq:canon} with $p=2$, in which all entries of $X$ and $Y$ outside of the two blocks are zero. In that case direct calculations show $\Tr(X^{2k}Y^{2l})=2\bigl(a_1^{2k}b_1^{2l}+a_2^{2k}b_2^{2l}\bigr)$. Let us consider two pairs with 
\[
  (a_1,a_2)=(1,i),\qquad (b_1,b_2)=(1,i)\quad\text{or}\quad(b_1,b_2)=(i,1).
\]
The traces of the powers of $X$ and of $Y$ do not distinguish these two pairs. Moreover, $\Tr(X^4Y^2)=\Tr(X^2Y^4)=0$ for both of them.  However, $\Tr(X^2Y^2)$ is equal to $4$ and to $-4$, respectively. Hence without $\Tr(X^2Y^2)$ the set of generators is not a separating set, which proves~(i).

Now let us consider $n=6$. The previous example works to show that $\Tr(X^2Y^2)$ is not removable. Next, choose the pairs~\eqref{eq:canon} with $p=3$ and
\[
  (a_1,a_2,a_3)=(1,2,3),\qquad (b_1,b_2,b_3)=(2,3,1)\quad\text{or}\quad(b_1,b_2,b_3)=(3,1,2).
\]
The values of $x_1,\dots,x_6$ and $y_1,\dots,y_6$ are again the same for these two pairs, and $w=98$ for both of them. However, $(u,v)$ is equal to $(458,698)$ and to $(698,458)$, respectively. Hence every separating subset of~\eqref{eq:gens} contains at least one of $u$ and $v$. It remains to show that the two sets in~(ii) are separating.

Let $(X,Y)$ and $(X',Y')$ be two anti-commuting pairs at which all generators~\eqref{eq:gens} except $v$ take the same values. We will prove that these generators already determine the value of $v$. Assume the contrary, say $v$ and $v'$ are the distinct values of $\Tr(X^2Y^4)$ at these pairs. If there is a relation linear in $v$ such as $cv+\dots =0$, where $c$ and other terms do not contain $v$, we can write it for $v'$ and subtract. Since $v\neq v'$, this forces $c=0$. Hence, focusing on the defining relations of  Theorem~\ref{thm:main} that contain $v$ linearly with coefficients in $x_i$'s only, we must have the following coefficients at $v$ to be equal to zero:
\[
\begin{array}{lcccccc}
  \text{bidegree} & (3,4) & (5,4) & (7,4) & (6,4) & (8,4)\\[2pt]
  \text{coefficient at } v & x_1 & x_3 & x_5 & -2(x_2^2+3x_4) & -2(x_2x_4+9x_6)
\end{array}
\]
 Therefore
\[
  x_1=x_3=x_5=0,\qquad x_4=-\frac{x_2^2}{3},\qquad x_6=\frac{x_2^3}{27},
\]
and by~\eqref{eq:CH} the characteristic polynomial of $X$ and of $X'$ is equal to
\[
  z^6-x_2z^4+\frac{x_2^2}{3}z^2-\frac{x_2^3}{27}=\Bigl(z^2-\frac{x_2}{3}\Bigr)^3.
\]
Thus $x_2/3$ is the only eigenvalue of $X^2$. Since $X^2$ and $Y$ commute, there is some basis in which $X^2$ is upper-triangular with $x_2/3$ on its diagonal and $Y$ is upper-triangular. This yields $v=\Tr(X^2Y^4)=\frac{x_2}{3}\Tr(Y^4)$ and since $\Tr(Y^4)$ is a polynomial in $y_1,\dots,y_4$,  it forces $v=v'$, a contradiction. Thus,  the generators without $v$ form a separating set. Analogous arguments establish that the generators without $u$ also form a separating set.
\end{proof}

Note that the minimality in Theorem~\ref{thm:sep} is understood with respect to inclusion. We do not claim that fourteen is the smallest possible number of elements of a separating set for $n=6$. For several $2\times2$ matrices, for example, a minimal separating set does not always have the smallest possible number of elements~\cite{E}. Similarly, for $n=2$ instead of four generators $\Tr(X)$, $\Tr(X^2)$, $\Tr(Y)$, $\Tr(Y^2)$ that form a minimal separating set one can replace $\Tr(X)$ by its square and its cube to have a minimal separating set of five invariants
\[
  \Tr(X)^2,\quad \Tr(X)^3,\quad \Tr(X^2),\quad \Tr(Y),\quad \Tr(Y^2).
\]
Indeed, $\Tr(X)$ is determined by $\Tr(X)^2$ and $\Tr(X)^3$ together, but not by only one of them. 

\section{An optimal homogeneous system of parameters}\label{sec:hsop}

In this section we investigate further the invariants of $\mathbb{C}[\mathcal{Z}_6/\!/\GL_6(\mathbb{C})]$. We will establish that this ring is Cohen--Macaulay by finding an explicit homogeneous system of parameters with the property that the rank of the Hironaka decomposition is minimal. We briefly recall the necessary notions and refer to~\cite{DK} for details.

Throughout this section, $\dim$ denotes the Krull dimension. Let $R=\bigoplus_{d\ge0}R_d$ be a finitely generated graded commutative $\mathbb{C}$-algebra with $R_0=\mathbb{C}$, and let $n=\dim R$. We say that homogeneous elements $f_1,\dots,f_n\in R$ of positive degree form a homogeneous system of parameters (hsop, for short) if $R$ is a finitely generated module over $\mathbb{C}[f_1,\dots,f_n]$. This holds if and only if $\dim R/(f_1,\dots,f_n)=0$. By the Noether normalization lemma an hsop always exists and the following criterion of Kemper decides whether there is an hsop with prescribed degrees.

\begin{theorem}[{\cite{K}, see also~\cite[Theorem~2.1]{T26a}}]\label{thm:kemper}
Let $d_1,\dots,d_n$ be positive integers. The algebra $R$ has an hsop $f_1,\dots,f_n$ with $\deg f_i=d_i$ if and only if
\[
  \dim R/\bigl(R_{d_i}\mid i\in M\bigr)\le n-|M|
\]
for every subset $M\subseteq\{1,\dots,n\}$, where $(R_{d_i}\mid i\in M)$ denotes the ideal generated by all elements of the degrees $d_i$, $i\in M$.
\end{theorem}

\begin{proposition}[{\cite[Proposition~2.6.3]{DK}}]\label{prop:CM}
The following conditions are equivalent:
\begin{itemize}
 \item some hsop of $R$ is a regular sequence;
  \item every hsop of $R$ is a regular sequence;
  \item $R$ is a free module over $\mathbb{C}[f_1,\dots,f_n]$ for every hsop $f_1,\dots,f_n$;
  \item $R$ is a free module over $\mathbb{C}[f_1,\dots,f_n]$ for some hsop $f_1,\dots,f_n$.
\end{itemize}
\end{proposition}

An algebra $R$ that satisfies these conditions is Cohen--Macaulay. In this case, for an hsop $f_1,\dots,f_n$, whose elements are often called primary invariants, there are homogeneous elements $\eta_1,\dots,\eta_r\in R$ such that $R$ is the following direct sum of $\mathbb{C}[f_1,\dots,f_n]$-modules:
\begin{equation}\label{eq:hironaka}
  R=\bigoplus_{j=1}^{r}\eta_j\,\mathbb{C}[f_1,\dots,f_n].
\end{equation}
This is the Hironaka decomposition of $R$, and $\eta_1,\dots,\eta_r$ are called secondary invariants. They form a basis of the free $\mathbb{C}[f_1,\dots,f_n]$-module $R$ and $r$ is the rank of this module. Let $H(R;t)=\sum_{d\ge0}\dim_{\mathbb{C}} R_d\,t^d$ be the Hilbert series of $R$. The Hironaka decomposition~\eqref{eq:hironaka} allows this series to be computed simply by
\begin{equation}\label{eq:hilbhir}
  H(R;t)=\frac{\sum_{j=1}^{r}t^{\deg\eta_j}}{\prod_{i=1}^{n}(1-t^{\deg f_i})}.
\end{equation}
Note that the value of the numerator at $t=1$ is equal to the rank $r$. Writing the Hilbert series as a reduced fraction $N(t)/D(t)$ with coprime numerator and denominator, we obtain that $D(t)$ divides $\prod_{i=1}^{n}(1-t^{\deg f_i})$ for every hsop $f_1,\dots,f_n$ of $R$. This gives restrictions on the degrees of an hsop.

An hsop is not unique. It is called optimal if the sum or the product of the degrees of its elements is the smallest possible. It is well-known that the rank is proportional to the product of the degrees and therefore, an hsop with the smallest product of degrees gives a Hironaka decomposition with the smallest rank.

For the sake of convenience let us denote  $\mathbb{C}[\mathcal{Z}_6/\!/\GL_6(\mathbb{C})]$ by $A$. By Theorem~\ref{thm:main}, $A$ is the quotient of the polynomial ring in fifteen generators~\eqref{eq:gens} by the ideal $I$ generated by the $28$ polynomials, and $\dim A=6$. We consider $A$ with the grading by the total degree, in which $x_i$ and $y_i$ have degree $i$, $w$ has degree $4$, and $u$ and $v$ have degree $6$.

\begin{theorem}\label{thm:hsop}
The polynomials
\begin{equation}\label{eq:hsop}
\begin{aligned}
  h_2&=x_2+y_2, & f_4&=w+x_1^4+y_1^4,\\
  g_4&=x_4+y_4+x_1^2y_1^2, & h_6&=x_6+y_6+x_1^3y_1^3+x_3y_3,\\
  m_6&=x_3^2-y_3^2+u-v, & f_{10}&=x_5^2-y_5^2+x_2^5-y_2^5
\end{aligned}
\end{equation}
form an optimal homogeneous system of parameters of $A$.
\end{theorem}

\begin{proof}
First, let us show that the polynomials~\eqref{eq:hsop} form an hsop. This can be verified directly in \texttt{Macaulay2}, and the following code is sufficient:
\begin{Verbatim}[samepage=true,fontsize=\small,frame=single,xleftmargin=0.5cm,xrightmargin=0.5cm]
loadPackage "Depth";
A = R/I;                    -- R and I as in the proof of Theorem 3.3
dim A                       -- 6
isRegularSequence({x2+y2, w+x1^4+y1^4, x4+y4+x1^2*y1^2,
    x6+y6+x1^3*y1^3+x3*y3, x3^2-y3^2+u-v,
    x5^2-y5^2+x2^5-y2^5}, A)    -- true
\end{Verbatim}
Since Krull dimension $\dim A$ coincides with the number of elements in the regular sequence above, this sequence is an hsop of $A$. By Proposition~\ref{prop:CM} $A$ is a free module over $\mathbb{C}[h_2,f_4,g_4,h_6,m_6,f_{10}]$ and thus, $A$ is Cohen--Macaulay. 

It remains to show that this hsop is optimal. The degrees of its elements are $2,4,4,6,6,10$, and we show that both their sum $32$ and their product $11520$ are the smallest possible. 

The reduced Hilbert series $N(t)/D(t)$ of $A$ in \texttt{Macaulay2} is returned by the following commands:
\begin{Verbatim}[samepage=true,fontsize=\small,frame=single,xleftmargin=0.5cm,xrightmargin=0.5cm]
H = hilbertSeries A;
S = QQ[t];
h = sub(value numerator H, vars S) /
    sub(value denominator H, vars S);
numerator h                                            -- N(t)
factor denominator h                                   -- D(t)
\end{Verbatim}
In particular, the denominator is
\begin{equation}\label{eq:D6}
  D(t)=(1-t)^6(1+t)^6(1+t^2)^2(1+t+t^2)^2(1-t+t^2)^2(1+t+t^2+t^3+t^4).
\end{equation}

Let $d_1,\dots,d_6$ be the degrees of an hsop of $A$. Then $D(t)$ divides $\prod_{i=1}^6(1-t^{d_i})$. Note that $1-t^d$ has no multiple roots, and a primitive root of unity of order $m$ is a root of $1-t^d$ if and only if $d$ is divisible by $m$. Hence, if $D(t)$ has such a root of multiplicity $k$, then at least $k$ of the degrees $d_1,\dots,d_6$ are divisible by $m$. By~\eqref{eq:D6}, this gives the following conditions:
\begin{center}
\begin{tabular}{lcl}
\toprule
factor of $D(t)$ & order of its roots & condition on the degrees\\
\midrule
$(1+t)^6$ & $2$ & all six are divisible by $2$\\
$(1+t^2)^2$ & $4$ & at least two are divisible by $4$\\
$(1-t+t^2)^2$ & $6$ & at least two are divisible by $6$\\
$1+t+t^2+t^3+t^4$ & $5$ & at least one is divisible by $5$\\
\bottomrule
\end{tabular}
\end{center}

Let $d_i=2e_i$. Then at least two of the $e_i$ are divisible by $2$, at least two of them are divisible by $3$ and at least one is divisible by $5$. Therefore, we can assign the five primes $2,2,3,3,5$ to the six numbers $e_1,\dots,e_6$ so that each $e_i$ is divisible by the primes assigned to it, and equal primes are assigned to different $e_i$.

First, consider the product. It follows that $\prod_{i=1}^6e_i$ is divisible by $2^2\cdot3^2\cdot5=180$, and hence $\prod_{i=1}^6d_i\ge2^6\cdot180=11520$.

Now consider the sum. If one prime is assigned to $e_i$, then $e_i$ is not less than this prime. If several primes are assigned to $e_i$, then $e_i$ is not less than their product, which is larger than their sum. Since there are six numbers and only five primes, at least one of the $e_i$ has no prime assigned to it, and for this number we have $e_i\ge1$. Therefore,
\[
  \sum_{i=1}^6e_i\ge(2+2+3+3+5)+1=16
  \quad\text{and}\quad
  \sum_{i=1}^6d_i\ge32.
\]
The equality holds only for the degrees $2,4,4,6,6,10$.
\end{proof}

Let us explain how the polynomials~\eqref{eq:hsop} were found. We follow the method of~\cite{T26a}, which consists of three steps. First, we find the degrees from the Hilbert series. By the proof above, the smallest degrees $d_1,\dots,d_6$ for which $D(t)$ divides $\prod_{i=1}^6(1-t^{d_i})$ are $2,4,4,6,6,10$, and in this case
\begin{equation}\label{eq:degs}
  (1-t^2)(1-t^4)^2(1-t^6)^2(1-t^{10})=D(t)(1-t+t^2-t^3+t^4).
\end{equation}
Therefore, we look for an hsop with these degrees.

Second, we make sure that an hsop with these degrees exists. This does not follow from the Hilbert series. For instance, for $n=3$ the denominator of the Hilbert series suggests the degrees $1,2,3$, but there is no hsop with these degrees~\cite{T26a}. So we use the criterion of Theorem~\ref{thm:kemper}. Every homogeneous element of $A$ of degree $d$ is a linear combination of the monomials of degree $d$ in the generators~\eqref{eq:gens}. Hence the left-hand side of the inequality in Theorem~\ref{thm:kemper} is the dimension of the set of those points of the variety $V(I)$ at which all monomials of degree $d_i$ vanish for every $i\in M$. Consider, for example, the subset $M$ that corresponds to the degrees $2,4,4$. The
monomials of degree $2$ are $x_1^2$, $x_1y_1$, $y_1^2$, $x_2$ and $y_2$, and all of them vanish if and only if $x_1=y_1=x_2=y_2=0$. The only monomials of degree $4$ that do not contain $x_1,y_1,x_2,y_2$ are $x_4$, $y_4$ and $w$. So we have to find the dimension of the subset of $V(I)$ that is given by the equations
\[
  x_1=x_2=x_4=y_1=y_2=y_4=w=0.
\]
With the help of \texttt{Macaulay2} we find that it is equal to $3$. Since $|M|=3$, the inequality of Theorem~\ref{thm:kemper} takes the form $3\le6-3$, and it holds. The other subsets $M$ are considered in the same way, and the inequality holds for all of them. Thus $A$ has an hsop with the degrees $2,4,4,6,6,10$.

Third, we find such an hsop explicitly. In \cite{T26a} random linear combinations of monomials were tested for this purpose. Here we take the optimal hsops for $n = 4$ and $n = 5$ found in \cite{T26a} as a model. Both of them contain the polynomials $x_2 + y_2$ and $w + x_1^4+ y_1^4$, and for $n = 5$ each polynomial of the hsop is either invariant under the interchange of $X$ and $Y$ or changes sign. Therefore, we fix $h_2 = x_2 + y_2$ and $f_4 = w + x_1^4 + y_1^4$, and we also take $g_4 = x_4 + y_4 + x_1^2y_1^2$ as in the hsop for $n = 4$. For each of the remaining degrees $6, 6, 10$ we take random linear combinations with coefficients $0$ and $\pm1$ of the monomials, which again are invariant under this interchange or change sign, test whether they form an hsop, and then remove monomials as long as the result is still an hsop with this property. After several steps we obtain the polynomials~\eqref{eq:hsop}.

\begin{remark}
We use this opportunity to correct a misprint in~\cite[Theorem~3.2]{T26a}. In the optimal hsop for $n=5$ given there the monomial $x_2y_2$ is missing, and the polynomial $x_4+y_4$ must be replaced by $x_4+y_4+x_2y_2$.\end{remark}

Now let us describe the Hilbert series of $A$ and the rank of the Hironaka decomposition. The numerator of the reduced
fraction $H(A;t)=N(t)/D(t)$ is $N(t)=\sum_{k=0}^{28}n_kt^k$, where $n_k=n_{28-k}$ and
\[
  (n_0,n_1,\dots,n_{14})=(1,3,6,12,22,37,62,93,131,177,225,268,308,332,340).
\]
Multiplying the numerator and the denominator by $1-t+t^2-t^3+t^4$, by~\eqref{eq:degs} we get the form~\eqref{eq:hilbhir} of the Hilbert series that corresponds to the hsop~\eqref{eq:hsop}:
\begin{equation*}
  H(A;t)=\frac{N^*(t)}{(1-t^2)(1-t^4)^2(1-t^6)^2(1-t^{10})}.
\end{equation*}
Here $N^*(t)=N(t)(1-t+t^2-t^3+t^4)=\sum_{k=0}^{32}n^*_kt^k$, where $n^*_k=n^*_{32-k}$ and
\[
  (n^*_0,n^*_1,\dots,n^*_{16})=(1,2,4,8,14,24,41,58,85,114,148,182,219,244,273,284,292).
\]
The coefficient $n^*_k$ is the number of secondary invariants of degree $k$. Their total number is $N^*(1)=N(1)=3694$, and this is the rank of $A$ as a module over $\mathbb{C}[h_2,f_4,g_4,h_6,m_6,f_{10}]$.

\begin{remark}
As in the case $n\le5$~\cite[Theorem 3.1]{T26a}, the algebra $A$ has no hsop consisting of bihomogeneous elements. Indeed, if $t$ counts the occurrences of $X$ and $s$ the occurrences of  $Y$, then \texttt{Macaulay2} gives the bigraded Hilbert series 
\[
  H(A;t,s)=\frac{N_6(t,s)}{\prod_{i=1}^{6}(1-t^i)(1-s^i)},
\]
where the polynomial $N_6(t,s)$ has $212$ terms, is coprime to the denominator and satisfies $N_6(1,1)=0$. As in the proof of~\cite[Proposition~2.1]{D}, the rank of $A$ over the subalgebra generated by such an hsop would be a multiple of $N_6(1,1)$, that is, zero, which is impossible.
\end{remark}

\subsection*{Acknowledgments} The \texttt{Macaulay2} file \texttt{ideal\_n6.m2} was written with Claude Code by Anthropic (models Claude Opus~5.5, Claude Opus~5.6 and Claude Fable~5.2), following the instructions of the authors. The tool was used to find the exact \texttt{Macaulay2} commands, to arrange the computations in the order of the paper and to run the computer experiments of Section~\ref{sec:hsop}, which made the computations short and reproducible. It was also used to check the language and the consistency of the text. The authors have carefully checked all the results and take full responsibility for them.

\subsection*{Disclosure statement} No potential conflict of interest was reported by the authors.

\subsection*{Data availability statement} The \texttt{Macaulay2} file \texttt{ideal\_n6.m2} is available as supplementary material to this manuscript. It reproduces all \texttt{Macaulay2} computations of this work, including the random search for the polynomials~\eqref{eq:hsop}, in several minutes and follows the order of the paper. It also verifies that the $28$ polynomials vanish on the pairs~\eqref{eq:canon} for all sixteen triples~\eqref{triples}, the inequalities of Theorem~\ref{thm:kemper} for the degrees $2,4,4,6,6,10$, the statement of the last remark of Section~\ref{sec:hsop} and the coefficients of $N(t)$ and $N^*(t)$.


\providecommand{\bysame}{\leavevmode\hbox to3em{\hrulefill}\thinspace}
\providecommand{\MR}{\relax\ifhmode\unskip\space\fi MR }
\providecommand{\MRhref}[2]{%
	\href{http://www.ams.org/mathscinet-getitem?mr=#1}{#2}
}
\providecommand{\href}[2]{#2}


\begin{thebibliography}{10}

\bibitem{Artin}
M.~Artin, \emph{On {A}zumaya algebras and finite dimensional representations of
	rings}, J. Algebra \textbf{11} (1969), no.~4, 532--563.

\bibitem{CL}
F.~B. Cavalcante and A.~Lopatin, \emph{Separating invariants of three nilpotent
	{$3\times3$} matrices}, Linear Algebra Appl. \textbf{607} (2020), 9--28.

\bibitem{CW}
X.~Chen and W.~Wang, \emph{Anti-commuting varieties}, Trans. Amer. Math. Soc.
\textbf{373} (2020), no.~3, 1597--1617.

\bibitem{DK}
H.~Derksen and G.~Kemper, \emph{Computational invariant theory}, 2nd ed.,
Encyclopaedia of Mathematical Sciences, vol. 130, Springer, Heidelberg, 2015.

\bibitem{D}
D.~\v{Z}. {\DJ}okovi\'{c}, \emph{Poincar\'{e} series of some pure and mixed
	trace algebras of two generic matrices}, J. Algebra \textbf{309} (2007),
no.~2, 654--671.

\bibitem{E}
J.~Elmer, \emph{The separating variety for {$2\times2$} matrix invariants},
Linear Multilinear Algebra \textbf{72} (2024), no.~3, 389--411.

\bibitem{EGT}
F.~Eshmatov, X.~Garc\'{\i}a-Mart\'{\i}nez, and R.~Turdibaev,
\emph{Noncommutative {P}oisson structure and invariants of matrices}, Adv.
Math. \textbf{469} (2025), Paper No. 110212.

\bibitem{FL}
R.~J.~S. Ferreira and A.~Lopatin, \emph{Minimal generating and separating sets
	for {$O(3)$}-invariants of several matrices}, Oper. Matrices \textbf{17}
(2023), no.~3, 639--651.

\bibitem{Ge}
M.~Gerstenhaber, \emph{On dominance and varieties of commuting matrices}, Ann.
of Math. (2) \textbf{73} (1961), no.~2, 324--348.

\bibitem{GS}
D.~R. Grayson and M.~E. Stillman, \emph{Macaulay2, a software system for
	research in algebraic geometry}, Available at
\url{https://macaulay2.com}.

\bibitem{K}
G.~Kemper, \emph{An algorithm to calculate optimal homogeneous systems of
	parameters}, J. Symbolic Comput. \textbf{27} (1999), no.~2, 171--184.

\bibitem{L}
A.~Lopatin, \emph{On {$m$}-tuples of nilpotent {$2\times2$} matrices over an
	arbitrary field}, Internat. J. Algebra Comput. \textbf{34} (2024), no.~8,
1253--1272.

\bibitem{MT}
T.~S. Motzkin and O.~Taussky, \emph{Pairs of matrices with property {$L$}.
	{II}}, Trans. Amer. Math. Soc. \textbf{80} (1955), no.~2, 387--401.

\bibitem{N26}
L.~Navruzova, \emph{A minimal generating set for the ring of invariants of the
	anti-commuting variety of {$6\times6$} matrices}, Bull. Inst. Math.
\textbf{9} (2026), no.~5, 119--126.

\bibitem{P}
C.~Procesi, \emph{The invariant theory of {$n\times n$} matrices}, Advances in
Math. \textbf{19} (1976), no.~3, 306--381.

\bibitem{R}
Ju.~P. Razmyslov, \emph{Trace identities of full matrix algebras over a field
	of characteristic zero}, Izv. Akad. Nauk SSSR Ser. Mat. \textbf{38} (1974),
723--756 (Russian). English translation: Math. USSR-Izv. \textbf{8} (1974),
727--760.

\bibitem{T25}
R.~Turdibaev, \emph{On the coordinate ring of the invariant anti-commuting
	variety}, Linear Multilinear Algebra \textbf{73} (2025), no.~16, 3667--3681.

\bibitem{T26a}
R.~Turdibaev, \emph{Optimal primary invariants of the invariant anti-commuting
	variety}, Bull. Inst. Math. \textbf{9} (2026), no.~1, 147--154.

\end{thebibliography}
\end{document}